\documentclass[11pt,a4paper]{article}
\usepackage[margin=28mm]{geometry}
\usepackage[T1]{fontenc}
\usepackage{mathpazo,amsmath,amssymb,amsthm,microtype,enumitem,needspace}
\usepackage{xcolor}
\usepackage{tikz}
\definecolor{figred}{RGB}{177,49,51}
\definecolor{figblue}{RGB}{32,84,143}
\definecolor{figteal}{RGB}{0,103,99}
\definecolor{figorange}{RGB}{200,120,20}
\tikzset{
  paper graph/.style={font=\small,color=black!80,line width=.65pt,
    line join=round,line cap=round,every node/.style={inner sep=1pt,text=black}},
  old part/.style={draw=black!60,fill=black!5,rounded corners=4pt,
    minimum width=7.5mm,minimum height=6mm},
  red vertex/.style={circle,fill=figred,text=white,minimum size=3.3mm},
  blue vertex/.style={rectangle,fill=figblue,text=white,minimum size=3mm},
  model edge/.style={draw=figteal,line width=1.7pt},
  optional edge/.style={dash pattern=on 3pt off 2.5pt}
}
\definecolor{maroon}{RGB}{128,0,0}
\newcommand{\defn}[1]{\textcolor{maroon}{\emph{#1}}}
\newcommand{\mathdefn}[1]{\ensuremath{\textcolor{maroon}{#1}}}
\definecolor{navy}{RGB}{0,0,128}
\usepackage[colorlinks=true,linkcolor=black,citecolor=black,urlcolor=navy]{hyperref}
\newtheorem{theorem}{Theorem}
\newtheorem*{structurerestatement}{Theorem~\ref{structure}}
\newtheorem*{twofoldrestatement}{Theorem~\ref{twofold}}
\newtheorem*{mixedrestatement}{Theorem~\ref{mixed}}
\newtheorem*{oddstructurerestatement}{Theorem~\ref{odd-structure}}
\newtheorem*{oddproperrestatement}{Theorem~\ref{odd-proper}}
\newtheorem{lemma}[theorem]{Lemma}
\newtheorem{corollary}[theorem]{Corollary}
\newtheorem{conjecture}{Conjecture}

\newcommand{\A}{\mathcal A}
\newcommand{\B}{\mathcal B}
\newcommand{\PP}{\mathcal P}
\newcommand{\QQ}{\mathcal Q}

\renewcommand{\geq}{\geqslant}
\renewcommand{\leq}{\leqslant}

\setlist{itemsep=3pt,topsep=5pt,leftmargin=2em}
\title{\vspace{-1.6em}\bfseries Hadwiger's Conjecture and Chordal Partitions}
\author{David R. Wood\thanks{School of Mathematics, Monash University,
Melbourne, Australia
(\href{mailto:david.wood@monash.edu}{\nolinkurl{david.wood@monash.edu}}).
Research supported by the Australian Research Council and by the
Natural Sciences and Engineering Research Council of Canada.}}
\date{\today}
\begin{document}
\maketitle
\begin{abstract}
Norin [arXiv:2612.26943] recently proved that $\chi(G)\leq 3\,h(G)-2$ for every non-empty graph $G$, where $\mathdefn{\chi(G)}$ is the \defn{chromatic number} and $\mathdefn{h(G)}$ is the \defn{Hadwiger number} of $G$. We interpret Norin's proof using chordal partitions, generalise for odd minors, and derive several clustered strengthenings. Here an improper colouring has \defn{clustering at most $c$} if each monochromatic component has at most $c$ vertices. We prove that every graph $G$ with $h(G)\geq 3$ has a $(2\,h(G)-1)$-colouring with clustering at most $2$ in which at least $h(G)+2$ colour classes are independent. This implies and strengthens the above bound of Norin. Let $\mathdefn{h_o(G)}$ be the \defn{odd Hadwiger number} of $G$. We prove that $\chi(G)\leq 3\,h_o(G)-1$ for every non-empty graph $G$. We also prove that every graph $G$ has a $2\,h_o(G)$-colouring with clustering at most $2$. We conjecture that $h_o(G)$ colours suffice and prove this conjecture for graphs of independence number at most $2$. As evidence for a conjectured optimal bound on the fractional chromatic number we prove that every graph $G$ is fractionally $\frac32 h(G)$-colourable with clustering at most $6$.
\end{abstract}

\section{Introduction}

In 1943, Hadwiger~\cite{H} famously conjectured that the chromatic number
$\chi(G)$ of every graph\footnote{All graphs are finite and simple.
Let $G$ be a graph with vertex set $\mathdefn{V(G)}$ and edge set
$\mathdefn{E(G)}$. For $S\subseteq V(G)$, let $\mathdefn{G[S]}$ be
the subgraph of $G$ induced by $S$ and let
$\mathdefn{G-S}:=G[V(G)\setminus S]$.
For $v\in V(G)$, write $\mathdefn{G-v}:=G-\{v\}$.
We identify each component of $G$ with its vertex set.
A path may have just one vertex.
A set $S\subseteq V(G)$ is \defn{connected} if $G[S]$ is connected,
and \defn{independent} if $G[S]$ has no edges.
For an integer $k\geq0$, a \defn{$k$-colouring} of $G$ assigns
one of $k$ colours to each vertex of $G$.
For each colour $a$, the \defn{colour class} of $a$ is the set of vertices of $G$ assigned $a$. A colouring of $G$ is \defn{proper} if every colour class is independent.
The \defn{chromatic number} $\mathdefn{\chi(G)}$ is the least $k$
for which $G$ has a proper $k$-colouring.
A graph $H$ is a \defn{minor} of $G$ if $H$ can be obtained from
a subgraph of $G$ by contracting zero or more edges.
After each contraction we delete loops and replace each set of
parallel edges by a single edge.
For an integer $t\geq0$, let $\mathdefn{K_t}$ be the complete
graph on $t$ vertices. A graph $G$ is \defn{$K_t$-minor-free}
if $K_t$ is not a minor of $G$.
Two disjoint sets $A,B\subseteq V(G)$ \defn{touch} if some edge of
$G$ has one end in $A$ and the other in $B$. 
A \defn{complete model} in $G$ is a family of pairwise disjoint
non-empty connected subsets of $V(G)$ that pairwise touch.
The members of the family are the \defn{branch sets} of the model.
A complete model with $t$ branch sets is a \defn{$K_t$ model}.
Thus $G$ contains a $K_t$ minor if and only if $G$ contains a $K_t$ model.} $G$ is at most its \defn{Hadwiger number $h(G)$}, defined to be the maximum  $t$ for which the complete graph $K_t$ is a minor of $G$. This would be a far-reaching generalisation of the 4-Colour Theorem for planar graphs, and is widely considered to be one of the most important problems in combinatorics; see the surveys by Norin~\cite{NorinSurvey} and Seymour~\cite{SeymourSurvey}.
OpenAI~\cite{OAI} disproved this conjecture, and 
Ryan~\cite{Ryan} modified OpenAI's construction to show that for
every $\varepsilon>0$ there are graphs $G$ with arbitrarily large
$h(G)$ such that $\chi(G)\geq(\tfrac32-\varepsilon)h(G)$.

Despite the disproof of Hadwiger's Conjecture, the following natural question remains unsolved:  how large can $\chi(G)$ be as a function of $h(G)$? Wagner~\cite{Wagner64} first showed that
$\chi(G)$ is bounded by a function of $h(G)$. A long sequence of papers improved the best known upper bound~\cite{DP,Kos82,Kos84,Lin,LL,Mader68,NPS,Thomason84,Thomason01}; see~\cite{OPW} for a detailed history. Norin and Steiner~\cite{NS} first proved that $\chi(G)\leq c\,h(G)$ for some unspecified constant $c$, the so-called \defn{Linear Hadwiger Theorem}. OpenAI~\cite[Theorem~1.1]{OAIlist} proved an analogous bound for list-chromatic-number. Oum, Postle and Wood~\cite{OPW} proved the explicit bound  $\chi(G)\leq30\,h(G)$. Norin~\cite{N} subsequently proved that $\chi(G)\leq 3\,h(G)-2$ for every non-empty graph $G$.

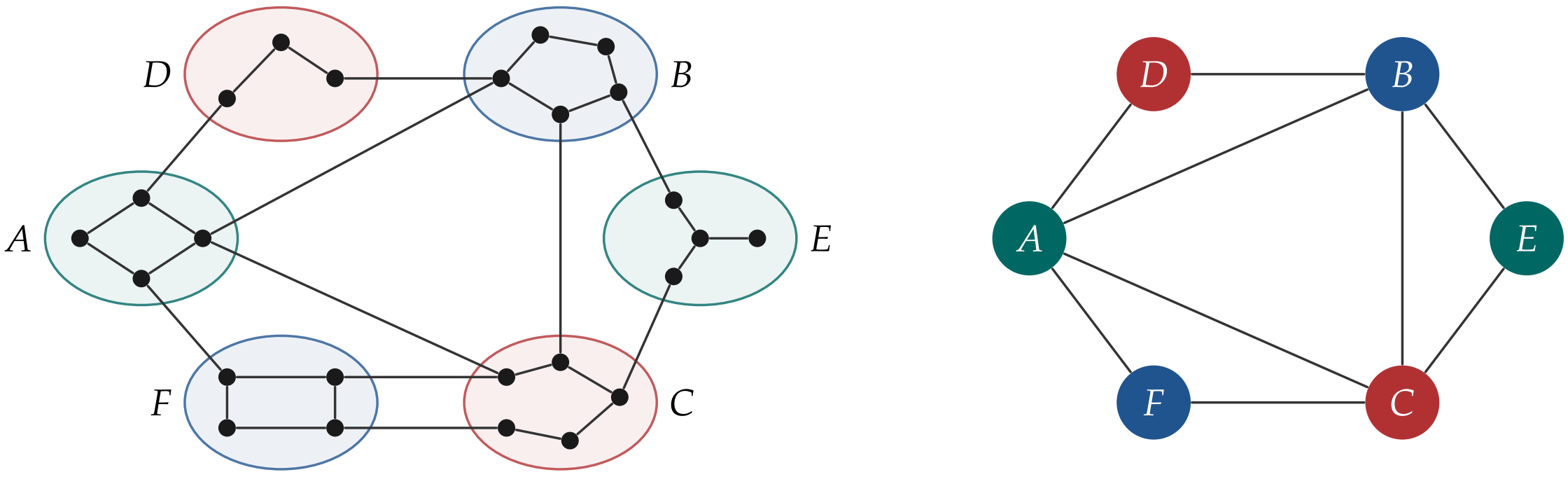
\begin{figure}[!htbp]
\centering\small
\begin{tikzpicture}[paper graph]
  \foreach \partname/\x/\y/\colour/\side in {
    A/-2.64/0/figteal/left, D/-1.32/1.55/figred/left,
    B/1.32/1.55/figblue/right, E/2.64/0/figteal/right,
    C/1.32/-1.55/figred/right, F/-1.32/-1.55/figblue/left}{
    \draw[draw=\colour!80,fill=\colour!8] (\x,\y)
      ellipse [x radius=.91cm,y radius=.63cm];
    \node[\side=9.8mm] at (\x,\y) {$\partname$};
    \node[circle,fill=\colour,text=white,minimum size=7mm]
      (\partname) at ({8.1+.89*\x},\y) {$\partname$};
  }
  \draw (A) -- (D) -- (B) -- (E) -- (C) -- (F) -- (A)
        (A) -- (B) -- (C) -- (A);
  \foreach \v/\x/\y in {
    a1/-2.64/.38, a2/-3.22/0, a3/-2.64/-.38, a4/-2.06/0,
    b1/.76/1.51, b2/1.13/1.92, b3/1.75/1.81, b4/1.87/1.38, b5/1.32/1.17,
    c1/.81/-1.31, c2/1.32/-1.17, c3/1.88/-1.5, c4/1.41/-1.91, c5/.81/-1.79,
    d1/-1.83/1.32, d2/-1.32/1.85, d3/-.81/1.51,
    e1/2.64/0, e2/2.39/.36, e3/3.18/0, e4/2.39/-.36,
    f1/-1.83/-1.31, f2/-1.83/-1.79, f3/-.81/-1.79, f4/-.81/-1.31}{
    \node[circle,fill=black!90,minimum size=4.7pt] (\v) at (\x,\y) {};
  }
  \draw (a1) -- (a2) -- (a3) -- (a4) -- (a1)
        (b1) -- (b2) -- (b3) -- (b4) -- (b5) -- (b1)
        (c1) -- (c2) -- (c3) -- (c4) -- (c5)
        (d1) -- (d2) -- (d3)
        (e2) -- (e1) -- (e4) (e1) -- (e3)
        (f1) -- (f2) -- (f3) -- (f4) -- (f1);
  \draw (a1) -- (d1) (d3) -- (b1) (b4) -- (e2) (e4) -- (c3)
        (c1) -- (f4) (c5) -- (f3) (f1) -- (a3)
        (a4) -- (b1) (b5) -- (c2) (c1) -- (a4);
\end{tikzpicture}
\caption{A connected chordal partition $\PP=\{A,B,C,D,E,F\}$ and the quotient $G/\PP$. }
\label{fig:chordal-partition}
\end{figure}

This paper describes the structure underlying Norin's proof in terms of chordal partitions, which we now introduce. Let $G$ be a graph and let $S\subseteq V(G)$.
A vertex $v\in V(G)\setminus S$ \defn{touches} $S$ if $v$ has a neighbour in $S$, and $v$ \defn{misses} $S$ if $v$ has no neighbour in $S$. A \defn{partition} $\mathdefn{\PP}$ of $G$ is a partition of $V(G)$ into non-empty sets called \defn{parts}. 
The partition $\PP$ is \defn{connected} if $G[A]$
is connected for every $A\in\PP$. The \defn{quotient} $\mathdefn{G/\PP}$
is the graph with vertex set $\PP$ in which distinct parts $A$ and
$B$ are adjacent if and only if $A$ and $B$ touch in $G$.
A \defn{chord} of a cycle in a graph $H$ is an edge of $H$ that joins
two non-consecutive vertices of the cycle. A graph $H$ is \defn{chordal}
if every cycle of length at least four in $H$ has a chord. The partition $\PP$ is \defn{chordal} if $G/\PP$ is chordal, as illustrated in Figure~\ref{fig:chordal-partition}. 
Andreae~\cite{A} first used chordal partitions, in his work on cop-number of $K_t$-minor-free graphs.
Other applications include generalised colouring numbers~\cite{HMQRS,GridMinor}, universal graphs~\cite{HMSTW}, approximate distance oracles~\cite{CCLMST}, padded metric decompositions~\cite{AGGNT} and graph product structure~\cite{CampbellEtAl,DHSW}.

Consider a connected chordal partition $\PP$ of a graph $G$. Contracting the parts gives $G/\PP$ as a minor of $G$. So each clique in $G/\PP$ has at most $h(G)$ vertices. Since chordal graphs are perfect~\cite{Berge}, $G/\PP$ is properly $h(G)$-colourable. In fact, $G/\PP$ has treewidth at most $h(G)-1$ (although we do not use this fact). The idea now is to construct a chordal partition $\PP$ in which each part has extra properties that can be combined with an $h(G)$-colouring of $G/\PP$ to conclude results about $G$. 

For a graph $G$, the \defn{independence number} $\mathdefn{\alpha(G)}$
is the maximum size of an independent set in $G$.
As explained by Illingworth and Wood~\cite[Section~5]{IW},
the method of Duchet and Meyniel~\cite{DM} constructs a connected
chordal partition $\PP$ of $G$ such that $|A|\leq 2\alpha(G[A])-1$ for every $A\in\PP$. It follows that $|V(G)|\leq(2\alpha(G)-1)h(G)$.
Reed and Seymour~\cite[(1.5)]{RS} proved a weighted analogue of the
Duchet--Meyniel partition result to conclude that $\chi_f(G)\leq 2\,h(G)$. Here 
the \defn{fractional chromatic number} $\mathdefn{\chi_f(G)}$ is
the minimum total weight of a fractional colouring of $G$, where a \defn{fractional colouring} of $G$ assigns
a non-negative weight to each independent set of $G$ so that,
for each $v\in V(G)$, the weights of the sets containing $v$ sum
to at least $1$.

Reed and Seymour~\cite[p.~149]{RS} asked whether every graph has a connected chordal partition in which each part induces a bipartite graph. If true, a product colouring with an $h(G)$-colouring of the quotient would show $\chi(G)\leq2\,h(G)$. Scott, Seymour and Wood~\cite{SSW} answered the question in the negative. Indeed, for every positive integer $k$ there is a graph $G$ such that every connected chordal partition of $G$ has a part that contains a $k$-clique.

To prove $\chi(G)\leq 3\,h(G)-2$, 
Norin~\cite{N} built on the proof of Reed and Seymour by using two
complete models that may overlap. We interpret Norin's proof using
two connected chordal partitions $\PP$ and $\QQ$ and disjoint sets
$R$ and $B$ with $R\cup B=V(G)$. The graph $G[R]$ is well-behaved
in $\PP$, and $G[B]$ is well-behaved in $\QQ$.

\Needspace{9\baselineskip}
\newcommand{\structurestatement}{%
Every graph $G$ has two connected chordal partitions $\PP$ and $\QQ$
of $G$ and disjoint sets $R$ and $B$ with $R\cup B=V(G)$ such that
\begin{enumerate}[label=(\roman*)]
\item for all $P\in\PP$ and $Q\in\QQ$, the graph $G[P\cap Q]$ is a
disjoint union of paths,
\item for each $P\in\PP$, the graph $G[P\cap R]$ has maximum degree at most $1$, and
\item for each $Q\in\QQ$, the set $Q\cap B$ is independent.
\end{enumerate}%
}
\begin{theorem}\label{structure}
\structurestatement
\end{theorem}

Properties (ii) and (iii) in Theorem~\ref{structure} imply that $\chi(G)\leq 3\,h(G)$. To see this, let $G$ be a graph and choose $\PP,\QQ,R,B$ as in
Theorem~\ref{structure}. Call the vertices in $\mathdefn{R}$ \defn{red}
and the vertices in $\mathdefn{B}$ \defn{blue}. As explained above, each of
$G/\PP$ and $G/\QQ$ has a proper $h(G)$-colouring.
For each $P\in\PP$, the graph $G[P\cap R]$ is bipartite by (ii).
A product colouring gives $\chi(G[R])\leq 2\,h(G)$.
For each $Q\in\QQ$, give every vertex of $Q\cap B$ the colour of $Q$
in $G/\QQ$. By (iii), this gives a proper $h(G)$-colouring of $G[B]$.
Using disjoint sets of colours for $R$ and $B$ gives
$\chi(G)\leq\chi(G[R])+\chi(G[B])\leq 3\,h(G)$. Thus Theorem~\ref{structure} implies a bound on $\chi(G)$ that is within $+2$ of Norin's bound. A refinement of this approach slightly improves Norin's bound (see Theorem~\ref{mixed}). 

The following intriguing question remains open: What is the infimum $c_\chi$ of the real numbers $c$ such that
$\chi(G)\leq c\,h(G)$ for every graph $G$?
Norin's upper bound and Ryan's lower bound imply $\frac32 \leq c_\chi\leq 3$. In 2022, Steiner~\cite[Conjecture~2]{Steiner} proposed a hypergraph conjecture that specialises to $\chi(G)\leq\lceil\tfrac32\,h(G)\rceil$ for every graph $G$. We conjecture that the ceiling can be omitted.

\begin{conjecture}\label{conj-proper}
Every graph $G$ satisfies $\chi(G)\leq \tfrac32\,h(G)$.
\end{conjecture}

Since $\chi_f(G)\leq\chi(G)$, Conjecture~\ref{conj-proper}
would imply the following strengthening of Reed and Seymour's bound.

\begin{conjecture}\label{conj-fractional}
Every graph $G$ satisfies $\chi_f(G)\leq \tfrac32\,h(G)$.
\end{conjecture}

It is widely considered that graphs with $\alpha\leq 2$ comprise a key case of Hadwiger-type conjectures~\cite[Section~4]{SeymourSurvey}.
As Oum, Postle and Wood~\cite{OPW} observed, a result of
B\"ohme, Kostochka and Thomason~\cite[Lemma~2.3]{BKT} implies that
$\chi(G)\leq \frac32\,h(G)$ for every graph $G$ with $\alpha(G)\leq 2$.
Thus Conjectures~\ref{conj-proper} and~\ref{conj-fractional} hold for these graphs.

\subsection{Clustered colouring}

Consider a  (not necessarily proper) vertex colouring of a graph $G$. For each colour class
$X$, the components of $G[X]$ are \defn{monochromatic components}.
For a positive integer $c$, the colouring has \defn{clustering
at most $c$} if every monochromatic
component has at most $c$ vertices. An edge of $G$ is
\defn{monochromatic} if its ends have the same colour. For example, a colouring has clustering at most $2$ if and only if the monochromatic edges form a matching. For results on clustered colouring in minor-closed classes, see \cite{NSSW,Wsurvey,CL,LiuDef,LLSub,LO,LW22,LW24,LW26,LWLayer,LWQuasi}.
Improving on a long sequence of results~\cite{DN,EKKOS,vdHW,KM,LO,LW22,LW26,Norin15,Wood10},
Dujmovi\'c, Esperet, Morin and Wood~\cite{DEMW} proved that every
graph $G$ has an $h(G)$-colouring with clustering bounded by a
function of $h(G)$. The number of colours is best possible regardless
of the clustering function~\cite{EKKOS,DEMW}. Inspired by the Linear Hadwiger Theorem, Pat Morin [personal communication, 2026] conjectured that the clustering bound can be independent of $h(G)$.

\begin{conjecture}\label{conj-constant}
There is a constant $c$ such that every graph $G$ has an
$h(G)$-colouring with clustering at most $c$.
\end{conjecture}

Since clustering at most $1$ is equivalent to proper colouring,
OpenAI's counterexample~\cite{OAI} rules out $c=1$.
We conjecture that $c=2$ suffices.

\begin{conjecture}\label{conj-two}
Every graph $G$ has an $h(G)$-colouring with clustering at most $2$.
\end{conjecture}

What if we allow twice as many colours as in Conjecture~\ref{conj-two}?
Van den Heuvel and
Wood~\cite[Theorem~1]{vdHW} showed (using chordal partitions) that every graph $G$ has a $2\,h(G)$-colouring with clustering at most $\max\{1,\lfloor h(G)/2\rfloor\}$. The following consequence of Theorem~\ref{structure} improves the clustering bound. 

\begin{corollary}\label{cor-half}
Every graph $G$ has a $2\,h(G)$-colouring with clustering at most $2$
in which at least $h(G)$ colour classes are independent.
\end{corollary}

\begin{proof}
Choose $\PP,\QQ,R,B$ as in Theorem~\ref{structure}.
Properly colour $G/\PP$ and $G/\QQ$ with disjoint sets of
$h(G)$ colours. Give each vertex in $R$ the colour of its part
in $\PP$ and each vertex in $B$ the colour of its part in $\QQ$.
Each monochromatic component lies in some $P\cap R$ or $Q\cap B$, so has at most two vertices.
Since each $Q\cap B$ is independent, the $h(G)$ colour classes on $B$ are independent.
\end{proof}

For $h(G)\geq3$, a more involved argument gives the next result.

\newcommand{\mixedstatement}{%
For any graph $G$ with $\mathdefn{h}=h(G)$ and for any integer $k$ with $2h-1\leq k\leq 3h-4$, $G$ has
a $k$-colouring with clustering at most $2$ in which at least
$2k-3h+4$ colour classes are independent.%
}
\begin{theorem}\label{mixed}
\mixedstatement
\end{theorem}

We prove Theorem~\ref{mixed} in Section~\ref{independent}. Three cases of Theorem~\ref{mixed} deserve highlighting:

\begin{itemize}
\item (with $k=3\,h(G)-4$) Every graph $G$ with $h(G)\geq2$ satisfies $\chi(G) \leq 3\,h(G)-4$. (The case $h(G)=2$ follows since $G$ is then a forest.)\ This is a slight improvement to Norin's bound, observed independently by Norin [personal communication, 2026]. 
\item     (with $k=2h(G)-1$) Every graph $G$ with $h(G)\geq 3$ has a $(2\,h(G)-1)$-colouring with clustering at most $2$ in which at least $h(G)+2$ colour classes are independent (improving the number of colours in Corollary~\ref{cor-half}).
    \item (with $k=2h(G)$) Every graph $G$ with $h(G)\geq 4$  has a $2\,h(G)$-colouring with clustering at most $2$ in which at least $h(G)+4$ colour classes are independent (improving the number of independent sets in Corollary~\ref{cor-half}).
\end{itemize}

Our next result is a clustered weakening of
Conjecture~\ref{conj-fractional}. Let $k\geq0$
be real and let $c\geq 1$ be an integer. Following Norin, Scott
and Wood~\cite{NSW}, a graph $G$ is \defn{fractionally
$k$-colourable with clustering at most $c$} if we can assign
non-negative weights to subsets of $V(G)$, such that 
the total weight is at most $k$; 
for each $v\in V(G)$, the sets
containing $v$ have total weight at least $1$; and
for each set
$X$ of positive weight, every component of $G[X]$ has at most
$c$ vertices. Conjecture~\ref{conj-fractional} asks
for $c=1$ when $k=\tfrac32\,h(G)$. We show that $c=6$ suffices.

\Needspace{6\baselineskip}
\newcommand{\twofoldstatement}{%
For every graph $G$, two distinct colours can be assigned to  each
vertex of $G$ from a palette of at most $3\,h(G)$ colours so that, for each
colour, the vertices receiving that colour induce a graph whose
components have at most $6$ vertices.
In particular, $G$ is fractionally $\tfrac32\,h(G)$-colourable with
clustering at most $6$.%
}
\begin{theorem}\label{twofold}
\twofoldstatement
\end{theorem}

To deduce the fractional bound, give each set $X\subseteq V(G)$
weight equal to half the number of colours whose colour class is $X$.
Since each vertex receives two distinct colours, the sets containing
that vertex have total weight $1$. The total weight of all sets is
at most $\tfrac32\,h(G)$.
We prove Theorem~\ref{twofold} in Section~\ref{fractional} using
three connected chordal partitions.

\subsection{Odd minors}\label{intro-odd}

Let $G$ and $H$ be graphs.
An \defn{odd $H$ model} in $G$ consists of pairwise vertex-disjoint trees $(\mathdefn{T_x}:x\in V(H))$ and a
labelling of their vertices with labels $0$ and $1$ such that the ends of each tree edge have different labels, and for each edge $xy$ of $H$, some edge of $G$ joining $T_x$ and $T_y$
has equally labelled ends. The graph $G$ contains $H$ as an \defn{odd minor} if $G$ has an odd
$H$ model. In particular, $G$ contains an \defn{odd $K_t$ minor} if
$G$ has an odd $K_t$ model. The \defn{odd Hadwiger number} $\mathdefn{h_o(G)}$ is
the largest integer $t$ such that $G$ contains an odd $K_t$ minor.
Every odd $K_t$ model gives a $K_t$ model, so $h_o(G)\leq h(G)$.
The gap can be arbitrarily large. For every integer $n\geq1$,
we have $h_o(K_{n,n})=2$ and $h(K_{n,n})=n+1$.

In 1993, Gerards and Seymour proposed the \defn{Odd Hadwiger
Conjecture}, which asserts that $\chi(G)\leq h_o(G)$ for
every graph $G$ (see Jensen and Toft~\cite[Section~6.5]{JT}
and Seymour~\cite[Section~7]{SeymourSurvey}).
This conjecture would imply Hadwiger's Conjecture.
Several bounds on the chromatic number for odd $K_t$-minor-free graphs were established~\cite{GGRSV,NSOdd,PostleOdd,SteinerOdd}. 
Steiner~\cite[Theorem~2]{SteinerOdd} proved that if every graph
with no $K_t$ minor is properly $k$-colourable, then every graph
with no odd $K_t$ minor is properly $2k$-colourable.
Thus the \defn{Linear Odd Hadwiger Theorem} follows from the
Linear Hadwiger Theorem of Norin and Steiner~\cite[Corollary~18]{NS}.
Steiner's result and Norin's bound~\cite{N} give
$\chi(G)\leq 6h_o(G)-4$ for every non-empty graph $G$.
We obtain a smaller bound by modifying the construction of
Theorem~\ref{odd-structure} below.

\newcommand{\oddproperstatement}{%
Every non-empty graph $G$ satisfies $\chi(G)\leq 3\,h_o(G)-1$.%
}
\begin{theorem}\label{odd-proper}
\oddproperstatement
\end{theorem}

K\"uhn, Sauermann, Steiner and Wigderson~\cite[Theorem~1.3]{KSSW}
disproved the Odd Hadwiger Conjecture. For every $\varepsilon>0$
and every sufficiently large integer $t$, they constructed a graph
$G$ with $\alpha(G)=2$, no odd $K_t$ minor and
$\chi(G)\geq(\tfrac32-\varepsilon)t$.
The coefficient $\tfrac32$ is asymptotically best possible for
graphs with $\alpha\leq 2$. Indeed, K\"uhn~et~al.~\cite[Proposition~1.5]{KSSW} proved that
every graph $G$ with $\alpha(G)\leq 2$ satisfies
$\chi(G)\leq\lceil\tfrac32\, h_o(G)\rceil$, and a result of Kawarabayashi, Wood and Yip~\cite[Theorem~5]{KWY} implies 
$\chi(G)\leq\tfrac32\,h_o(G)$. As observed by K\"uhn~et~al.~\cite{KSSW},
applying Steiner's theorem with $k=t-1$ would give
$\chi(G)\leq 2\,h_o(G)$ if Hadwiger's Conjecture were true.
The lower bound of K\"uhn~et~al.~\cite{KSSW} and the result for graphs with $\alpha\leq 2$
suggest the following stronger conjecture.

\begin{conjecture}\label{conj-odd-proper}
Every graph $G$ satisfies $\chi(G)\leq \tfrac32\,h_o(G)$.
\end{conjecture}

Since $h_o(G)\leq h(G)$, Conjecture~\ref{conj-odd-proper}
implies Conjecture~\ref{conj-proper}.

Chordal partitions have been studied in the setting of graphs excluding an odd minor. Kawarabayashi and Reed~\cite{KR} adapted the method of Reed and Seymour~\cite{RS} to prove that $\chi_f(G)\leq 2\,h_o(G)+2$. Steiner~\cite[Lemma~2.2 and Theorem~2.3]{SteinerCluster} generalised the chordal partition theorem of van den Heuvel and Wood~\cite[Theorem~11]{vdHW} to graphs with no odd $K_t$ minor.
A partition $\PP$ of $G$ \defn{defines an odd model} of $G/\PP$ if
$G$ has an odd $G/\PP$ model $(T_A:A\in\PP)$ in which $T_A$ is a spanning tree of
$G[A]$ for each $A\in\PP$.
Section~\ref{odd} establishes the following result by combining Steiner's construction with the method used to prove Theorem~\ref{structure}.

\Needspace{7\baselineskip}
\newcommand{\oddstructurestatement}{%
Every graph $G$ has two connected chordal partitions $\PP$ and $\QQ$
and disjoint sets $R,B$ with $R\cup B=V(G)$ such that
\begin{enumerate}[label=(\roman*)]
\item $\PP$ defines an odd model of $G/\PP$, and $\QQ$ defines an odd model of $G/\QQ$,
\item $G[P\cap R]$ has maximum degree at most $1$ for each $P\in\PP$, and
\item $G[Q\cap B]$ has maximum degree at most $1$ for each $Q\in\QQ$.
\end{enumerate}%
}
\begin{theorem}\label{odd-structure}
\oddstructurestatement
\end{theorem}

By Theorem~\ref{odd-structure}(i), every clique in
$G/\PP$ or $G/\QQ$ has at most $h_o(G)$ vertices. 
Since chordal graphs are perfect, $G/\PP$ and $G/\QQ$ are
$h_o(G)$-colourable. 
Steiner~\cite[Theorem~1.3]{SteinerCluster} generalised the above-mentioned clustering result of
van den Heuvel and Wood~\cite[Theorem~1]{vdHW} to odd minors. In particular, every graph $G$ has a $2\,h_o(G)$-colouring with clustering at
most $\max\{1,\lceil (h_o(G)-1)/2\rceil\}$. 
Theorem~\ref{odd-structure} and the same proof as that of Corollary~\ref{cor-half} gives the following constant bound on the clustering with the same number of colours.

\begin{corollary}\label{odd-cluster}
Every graph $G$ has a $2\,h_o(G)$-colouring with clustering at most $2$.
\end{corollary}


We conjecture that the number of colours in
Corollary~\ref{odd-cluster} can be halved.

\begin{conjecture}\label{conj-odd-cluster}
Every graph $G$ has an $h_o(G)$-colouring with clustering at most $2$.
\end{conjecture}

Since $h_o(G)\leq h(G)$, Conjecture~\ref{conj-odd-cluster}
implies Conjecture~\ref{conj-two}.
Theorem~\ref{thm-alpha} in Section~\ref{alpha-two} establishes
Conjecture~\ref{conj-odd-cluster} for graphs with $\alpha\leq 2$. 
Thus all six conjectures hold for these graphs.

\section{Constructing the partitions}\label{construction}

To prove Theorem~\ref{structure}, we iteratively process the vertices of $G$, maintaining two chordal partitions of the processed vertices. For each component
$C$ of the graph induced by the unprocessed vertices, the parts of
each partition that touch $C$ form a complete model. 
If a vertex of $C$ touches every branch set of one model, we can
easily process that vertex. Otherwise we use the following lemma
of Norin~\cite[Claim~(7)]{N} to choose a path to process.
The families $\A$ and $\B$ represent the two models and may overlap.
Reed and Seymour~\cite{RS} used paths of this type
between two parts of a single model.

\begin{lemma}\label{path}
Let $G$ be a graph. Let $C$ be a non-empty subset of $V(G)$ such
that $G[C]$ is connected. Let $\A$ and $\B$ be families of subsets of
$V(G)\setminus C$ such that each member of either family touches $C$.
Suppose that for each $v\in C$ there exist $P_v\in\A$ and $Q_v\in\B$
such that $v$ has no neighbour in $P_v\cup Q_v$.
Then there are $P\in\A$, $Q\in\B$ and an induced path
$x_0\ldots x_\ell$ in $G[C]$ with $\ell\geq 1$ such that
$x_0$ is the unique vertex of the path with a neighbour in $P$ and
$x_\ell$ is the unique vertex of the path with a neighbour in $Q$.
\end{lemma}
\begin{proof}
Choose an inclusion-minimal non-empty set $\mathdefn{T}\subseteq C$ such that
$G[T]$ is connected and $T$ touches every member of $\A\cup\B$.
No vertex of $C$ touches every member of $\A$, so $|T|\geq 2$.
Let $x$ be a leaf of a spanning tree of $G[T]$.
Since $G[T\setminus\{x\}]$ is connected, minimality implies that
some member of $\A\cup\B$ does not touch $T\setminus\{x\}$.
By symmetry, suppose that this member is $P\in\A$.
Thus $x$ is the only vertex of $T$ that touches $P$.
Choose $Q\in\B$ that $x$ misses. Since $T$ touches $Q$, we can
choose a shortest path in $G[T]$ from $x$ to a vertex that touches $Q$.
The path is induced and has positive length. Among its vertices,
only the last touches $Q$ and only $x$ touches $P$. If the roles of $\A$ and $\B$ were
interchanged, reverse the path.
\end{proof}

We now prove the following theorem from the introduction.

\begin{structurerestatement}
\structurestatement
\end{structurerestatement}

\begin{proof}[Proof of Theorem~\ref{structure}]
Let $\mathdefn{S_i}\subseteq V(G)$ be the set of vertices processed
in the first $i$ steps. We construct two partitions $\mathdefn{\PP_i}$
and $\mathdefn{\QQ_i}$ of $S_i$ into sets that are connected in $G$.
Initially $S_0=\varnothing$ and both partitions are empty.
We regard a part and its subsequent enlargements as the same part.
We never split a part or merge two parts.

Let $C$ be a component of $G-S_i$. A part $A$ of either partition
is \defn{active at $C$} if $A$ touches $C$ in $G$. We maintain the following invariant for every component $C$ of $G-S_i$.
\begin{quote}
Any two distinct parts of $\PP_i$ active at $C$ touch, and any two
distinct parts of $\QQ_i$ active at $C$ touch.
\end{quote}
The invariant holds initially since both partitions are empty.

\smallskip\noindent
\emph{Construction.}
Suppose that $S_i\ne V(G)$. Choose a component $C$ of $G-S_i$.
Let $\mathdefn{\A_i}$ and $\mathdefn{\B_i}$ be the sets of parts of
$\PP_i$ and $\QQ_i$, respectively, that are active at $C$.
In step $i+1$ we select a non-empty set $\mathdefn{Z}\subseteq C$,
called a \defn{block}, and put $\mathdefn{S_{i+1}}:=S_i\cup Z$.
For $u,v\in V(G)$, we say that $u$ is \defn{earlier} than $v$ if
the step that adds $u$ precedes the step that adds $v$.
In each case below, all parts not mentioned remain unchanged.

\smallskip\noindent
\emph{Singleton step.}
Suppose that some $x\in C$ touches every member of $\A_i$.
Put $\mathdefn{Z}:=\{x\}$. We call $Z$ a \defn{singleton block}.
Add $Z$ to $\PP_i$ as a new part.
If $x$ has a neighbour in $S_i$, choose a part $Q\in\QQ_i$ that
contains such a neighbour and replace $Q$ by $Q\cup Z$.
If $x$ has no neighbour in $S_i$, also add $Z$ to $\QQ_i$ as a new
part. Record $\PP$ as the \defn{chosen partition}
of $x$. If some $x\in C$ touches every member of $\B_i$, we may instead
interchange the roles of $\PP$ and $\QQ$ and record $\QQ$
as the chosen partition of $x$.

\smallskip\noindent
\emph{Path step.}
If no singleton step is possible, then each vertex of $C$ misses
some member of $\A_i$ and some member of $\B_i$.
Apply Lemma~\ref{path} to obtain $P\in\A_i$, $Q\in\B_i$
and an induced path $x_0\ldots x_\ell$ in $G[C]$ (see Figure~\ref{fig:path-blocks}).
Among the vertices of this path, only $x_0$ touches $P$ and only
$x_\ell$ touches $Q$. Call $\mathdefn{Z}:=\{x_0,\ldots,x_\ell\}$
a \defn{path block}. Replace $P$ by $P\cup Z$ in $\PP_i$
and $Q$ by $Q\cup Z$ in $\QQ_i$.
Record the ordered path and the two parts.

\begin{figure}[!htbp]
\centering\small
\begin{tikzpicture}[paper graph,xscale=1.3,yscale=1.1,
  P part/.style={draw=figteal!85,rounded corners=5pt},
  Q part/.style={draw=figorange!90,rounded corners=5pt},
  chosen/.style={line width=1.2pt},
  old vertex/.style={circle,fill=black!90,minimum size=4.7pt,inner sep=0pt},
  free vertex/.style={circle,draw=black!80,fill=white,minimum size=5pt,
    inner sep=0pt}]
  \fill[figteal!13] (-.05,-.24) rectangle (1.25,.54);
  \fill[figteal!5] (2.35,-.24) rectangle (6.05,.54);
  \fill[figorange!7,fill opacity=.6] (-.09,-.54) rectangle (3.69,.24);
  \fill[figorange!16,fill opacity=.6] (4.71,-.54) rectangle (6.09,.24);
  \draw[P part,chosen] (-.05,-.24) rectangle (1.25,.54);
  \draw[P part] (2.35,-.24) rectangle (6.05,.54);
  \draw[Q part] (-.09,-.54) rectangle (3.69,.24);
  \draw[Q part,chosen] (4.71,-.54) rectangle (6.09,.24);
  \node[anchor=east] at (-.17,.27) {$P$};
  \node[anchor=east] at (-.17,-.3) {$Q'$};
  \node[anchor=west] at (6.13,.27) {$P'$};
  \node[anchor=west] at (6.17,-.3) {$Q$};
  \node[old vertex] (a) at (.6,0) {};
  \node[old vertex] (b) at (3,0) {};
  \node[old vertex] (c) at (5.4,0) {};
  \draw (a) -- (b) -- (c);
  \draw[draw=black!45,fill=black!4,rounded corners=8pt]
    (-.09,-.95) rectangle (6.09,-2.75);
  \node[anchor=west] at (6.17,-1.85) {$C$};
  \foreach \j in {0,...,4}{ \coordinate (x\j) at ({.6+1.2*\j},-1.95); }
  \node[free vertex] (y1) at (1.8,-1.35) {};
  \node[free vertex] (y2) at (4.2,-1.35) {};
  \draw (a) -- (x0) (b) -- (x2) (c) -- (x4);
  \draw (x0) -- (x4) (y1) -- (x1) (y2) -- (x3);
  \draw[figred,line width=1.8pt] (x3) -- (x4);
  \foreach \j in {0,2}{ \node[blue vertex] at (x\j) {}; }
  \foreach \j in {1,3,4}{ \node[red vertex] at (x\j) {}; }
  \foreach \j in {0,...,4}{ \node[below=2.6mm] at (x\j) {$x_{\j}$}; }
\end{tikzpicture}
\caption{A path step, where the parts $P,P'$ of $\PP_i$ and $Q,Q'$ of $\QQ_i$ are all active at the component $C$ of $G-S_i$.  Only $x_0$ touches $P$ and only $x_4$ touches $Q$.
}
\label{fig:path-blocks}
\end{figure}
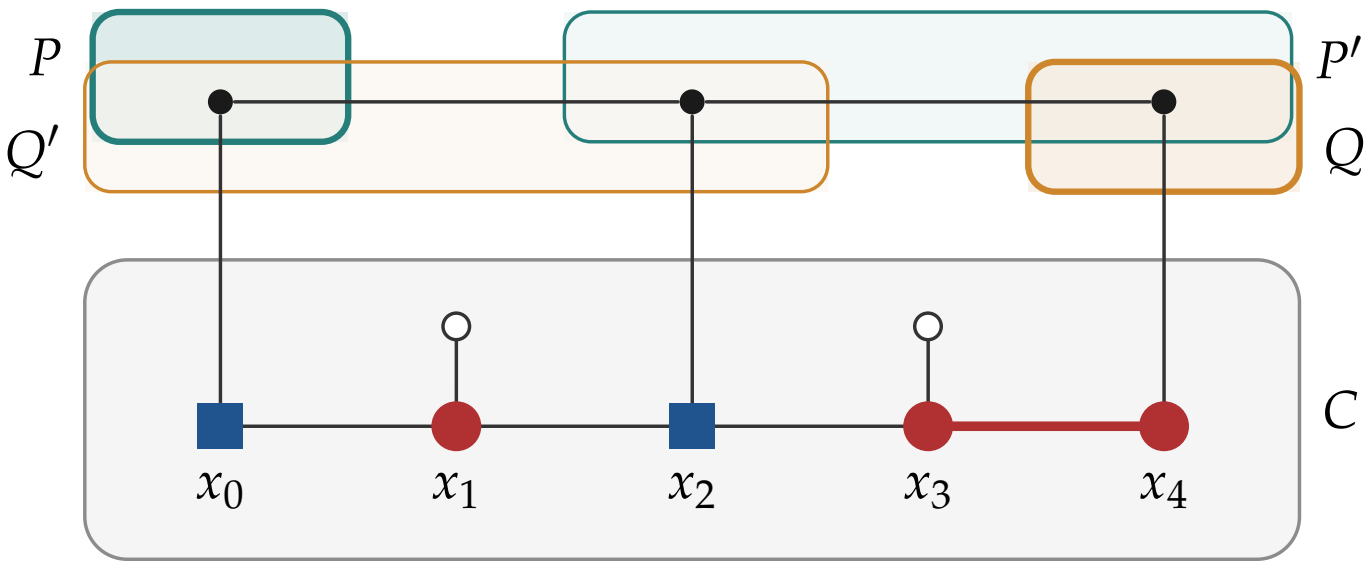

\smallskip\noindent
\emph{Preservation of the invariant.}
In each partition, $Z$ forms a new part or is added to a single
existing part. Since $Z$ is disjoint from $S_i$, both $\PP_{i+1}$
and $\QQ_{i+1}$ partition $S_{i+1}$. All parts remain connected
since $G[Z]$ is connected and $Z$ touches each part enlarged in
this step.
Each new part touches every previously active part at $C$ in the
same partition. To see this, observe that only a singleton step
creates a new part. In the chosen partition the assertion follows
from the choice of $x$. In the other partition a new part is created
only when $x$ has no neighbour in $S_i$. In this case no part of
the chosen partition was active at $C$, since $x$ touched every such part. 
As the parts cover $S_i$, no edge joins $C$ to $S_i$.
Thus neither partition had an active part at $C$.
Now let $D$ be a component of $G-S_{i+1}$.
If $D$ is disjoint from $C$, then $D$ was a component of $G-S_i$
and no edge joins $D$ to $Z$. Hence the same parts remain active
at $D$, even if some have grown. Otherwise $D\subseteq C$.
Each part active at $D$ is new or was active at $C$ before the step,
since every enlarged part previously touched $C$.
In each partition the previously active parts still pairwise touch
by induction. Each new part touches all these parts by the preceding
paragraph.

Each step processes at least one vertex, so $S_m=V(G)$ for some
$m\leq |V(G)|$. Put $\mathdefn{\PP}:=\PP_m$ and
$\mathdefn{\QQ}:=\QQ_m$.

\smallskip\noindent
\emph{Chordality.}
No step creates an adjacency between two existing parts of the
same partition. Indeed, an edge creating such an adjacency would
join $Z$ to an old part that touches $C$. The part enlarged by $Z$
also touched $C$, so the invariant implies that the two parts were
already adjacent. Order the parts of $\PP$ by the step in which each was created.
Suppose that step $i+1$ creates a part $P$ in a component $C$ of
$G-S_i$. The earlier neighbours of $P$ in $G/\PP$ are precisely
the parts $P'\in\PP$ for which $P'\cap S_i\in\A_i$.
These neighbours form a clique by the invariant.
This is the ordering in the characterisation of chordal graphs
due to Dirac~\cite{D} and Fulkerson and Gross~\cite{FG}.
To see directly that $G/\PP$ is chordal, consider the last vertex
in this order on any cycle of length at least four in $G/\PP$.
The two neighbours of this vertex on the cycle are adjacent,
so the edge joining them is a chord.
The same argument applies to $G/\QQ$.

\smallskip\noindent
\emph{Property (i).}
Fix $P\in\PP$ and $Q\in\QQ$. Each block that meets $P\cap Q$ lies
entirely in $P\cap Q$, since no part is ever split. A singleton
block creates a new part in at least one partition, so no earlier
vertex belongs to the same intersection.
Now let $Z\subseteq P\cap Q$ be a path block added in step $i+1$,
with $G[Z]=x_0\ldots x_\ell$. Among the vertices of $Z$, only
$x_0$ touches $P\cap S_i$ and only $x_\ell$ touches $Q\cap S_i$.
Since $\ell\geq 1$, no vertex of the block has a neighbour
in an earlier block of $P\cap Q$. Thus no edge joins distinct
blocks in $P\cap Q$. Each block induces a path, possibly a single
vertex, as required. (Note that property (i) is never used; we consider it of independent interest.)\

\smallskip\noindent
\emph{Properties (ii) and (iii).}
For each singleton block $\{x\}$, put $x$ in $R$ if $\PP$ was
chosen for $x$, and in $B$ otherwise.
For each path block $Z$ with recorded path $x_0\ldots x_\ell$,
put $x_j$ in $B$ for even $j<\ell$ and in $R$ for odd $j<\ell$.
Put $x_\ell$ in $R$. The only edge of $G[Z]$ that can have both
ends in the same set is $x_{\ell-1}x_\ell$. Both ends of this edge
are red exactly when $\ell$ is even (see Figure~\ref{fig:path-blocks}).

Assign each red vertex to its part in $\PP$ and each blue vertex
to its part in $\QQ$.
No vertex has an earlier neighbour in its assigned part.
Indeed, a singleton step creates the assigned part. In a path step
that enlarges $P\in\PP_i$ and $Q\in\QQ_i$, only $x_0$ on the path
touches $P$, and $x_0$ is blue. Only $x_\ell$ touches $Q$, and $x_\ell$
is red. Thus for each $P\in\PP$ the edges of $G[P\cap R]$ form a
matching, and for each $Q\in\QQ$ the set $Q\cap B$ is independent.
\end{proof}

\section{Independent colour classes in clustered colourings}\label{independent}

We now prove the following theorem from the introduction.

\begin{mixedrestatement}
\mixedstatement
\end{mixedrestatement}

Note that a weaker bound follows immediately from Theorem~\ref{structure}.
Indeed, choose
$\PP,\QQ,R,B$ as in Theorem~\ref{structure}. Properly colour
$G/\PP$ and $G/\QQ$ with disjoint sets of $h$ colours and colour
the vertices of $G$ as in Corollary~\ref{cor-half}.
This gives $h$ independent colour classes on $B$ and $h$ colour
classes on $R$ that each induce a graph of maximum degree at most $1$.
Split each of $k-2h$ classes on $R$ into two independent sets. The resulting $k$-colouring has at least
$h+2(k-2h)=2k-3h$ independent colour classes.

\begin{proof}[Proof of Theorem~\ref{mixed}]
Let $G$ be a graph and put $\mathdefn{h}=h(G)$. We may assume that
$h\geq 3$ since otherwise the range of $k$ is empty.
Take disjoint sets $\mathdefn{I}$ and
$\mathdefn{M}$ of $h+2$ and $h-3$ colours, respectively.
We construct a colouring in which each colour in $I$ has an
independent colour class and each colour in $M$ has a colour class
that induces a graph of maximum degree at most $1$.
This proves the theorem for $k=2h-1$. For larger $k$, split each
of $k-(2h-1)$ classes of colours in $M$ into two independent sets.
Since $k\leq 3h-4$, there are enough such classes.
The number of independent classes is then at least
$h+2+2\bigl(k-(2h-1)\bigr)=2k-3h+4$.

\smallskip\noindent
\emph{The recursive construction.}
We adapt the argument of Norin~\cite{N} using two connected chordal
partitions of $G$. Different components of the uncoloured graph
may use different pairs of partitions.

Suppose that we are to colour $G[C]$, where $C$ is a part of
both partitions $\PP$ and $\QQ$. Let $\mathdefn{\A}$ and
$\mathdefn{\B}$ be the families of parts that touch $C$ in $\PP$
and $\QQ$, respectively. We require that the members of $\A$
pairwise touch and the members of $\B$ pairwise touch.
For each part in either family, choose a set of colours from
$I\cup M$, called the \defn{palette} of the part at $C$.
A part common to both families has a separate palette in each.
The palettes at $C$ are pairwise disjoint and satisfy the following
conditions.
\begin{enumerate}[label=(\roman*)]
\item The palette of each part in $\B$ consists of one colour in $I$.
\item The palette of each part in $\A$ consists of one colour in $M$,
except that at most one part $\mathdefn{P_0}$ may have a palette
consisting of two colours in $I$.
\end{enumerate}
For each $v\in C$, the colour of $v$ must lie outside the palette
of each part in $\A$ or $\B$ that $v$ touches.

We prove the following claim by induction on $|C|$. For every such
choice of partitions and palettes, $G[C]$ has a colouring from
$I\cup M$ that respects the palette restrictions and satisfies the
following two conditions. Each colour in $I$ has an independent
colour class. Each colour in $M$ has a colour class that induces a
graph of maximum degree at most $1$.

The palette restrictions record everything about the colouring
outside $C$ that matters for $G[C]$. In each step below we colour a
non-empty set $Z\subseteq C$ and apply the claim to each component
$H$ of $G[C\setminus Z]$. The restrictions at $H$ include those at
$C$ and forbid, at each vertex of $H$, the colours of its neighbours
in $Z$. Thus the colourings of $G[Z]$ and of the components $H$
combine to give the required colouring of $G[C]$. Applying the claim
to each component of $G$ proves the theorem.

Initially take both partitions to consist of the components of $G$.
For each such component $C$, both families are empty, so there are
no restrictions.

Since $\B\cup\{C\}$ is a complete model, $|\B|\leq h-1$.
Thus at most $h+1$ colours in $I$ occur in the palettes.
Choose a colour $\mathdefn{\gamma}\in I$ outside all palettes.
If $P_0$ is absent, at least three colours in $I$ are available.

At each step we colour a non-empty set $\mathdefn{Z}\subseteq C$ and recurse
separately on each component $\mathdefn{H}$ of $G[C\setminus Z]$.
For each $H$ we update each partition by replacing $C$ by $H$
and either making $C\setminus H$ a new part or adding $C\setminus H$
to a part that touches $C$.
Only parts touching $H$ retain palettes, which are unchanged
unless specified otherwise.

For the singleton and path steps, $G[Z]$ is connected.
Thus $C\setminus H$ is connected, since every component of
$G[C\setminus Z]$ other than $H$ touches $Z$. We enlarge only
parts that touch $Z$, and create a new part only when $Z$ touches
every part of the corresponding family. These rules preserve
chordality. Indeed, deleting $C$ from either quotient leaves a
chordal graph. Enlarging an old part creates no new adjacency
between old parts, since the parts that touch $C$ already form
a clique. A new part has this clique as its neighbourhood before
$H$ is added. Every neighbour of $H$ belongs to the old clique
or is the new part. Thus each vertex added to the quotient has
pairwise adjacent earlier neighbours, which preserves chordality.

\smallskip\noindent
\emph{A new part in $\QQ$.}
Suppose that some $x\in C$ touches every part in $\B$.
Take $Z=\{x\}$ and give $x$ colour $\gamma$.
For each $H$, make $C\setminus H$ a new part in $\QQ$ with palette
$\{\gamma\}$. If $x$ has a neighbour outside $C$, add
$C\setminus H$ to a part in $\A$ that $x$ touches.
Otherwise $\B$ and hence $\A$ are empty. In this case make
$C\setminus H$ a new part in
$\PP$ with two colours in $I\setminus\{\gamma\}$.
Every neighbour of $x$ in $H$ must avoid $\gamma$.
Henceforth assume that each vertex of $C$ misses some part in $\B$.

\smallskip\noindent
\emph{The path step.}
Suppose that the path in the conclusion of Lemma~\ref{path} exists.
Thus for some $P\in\A$ and $Q\in\B$ there is an induced path
$x_0\ldots x_\ell$ in $G[C]$ with $\ell\geq 1$ on which only
$x_0$ touches $P$ and only $x_\ell$ touches $Q$.
Let $Z=\{x_0,\ldots,x_\ell\}$ and let $\mathdefn{b}$ be the colour of $Q$.

If $P$ has two colours, give $x_0$ colour $b$ and alternate the two
colours of $P$ on $x_1,\ldots,x_\ell$. Otherwise let $\mathdefn{a}\in M$ be the
colour of $P$. Alternate $b$ and $a$ on $x_0,\ldots,x_{\ell-1}$,
starting with $b$, and give $x_\ell$ colour $a$. Only the last
edge can be monochromatic, and then both ends have colour $a\in M$.

Every vertex of $Z$ coloured from the palette of $P$ misses $P$,
and every vertex coloured $b$ misses $Q$. Thus the colouring of
$G[Z]$ respects all palette restrictions. For each $H$, add
$C\setminus H$ to $P$ in $\PP$ and to $Q$ in $\QQ$.
Every vertex of $H$ that touches $Z$ must now avoid both palettes.

\smallskip\noindent
\emph{A new part in $\PP$.}
Suppose that neither previous step applies. By Lemma~\ref{path},
the set $\mathdefn{X}:=\{x\in C:x\text{ touches every part in }\A\}$
is non-empty. If some colour in $M$ belongs to no palette, use
that colour as a one-colour palette for a new part in $\PP$.
If $P_0$ is absent, we may instead use two available colours in $I$.
In either case choose $x\in X$, take $Z=\{x\}$ and give $x$ a
colour from the new palette. For each $H$, make $C\setminus H$
the new part in $\PP$ with this palette. Since $\B$ is non-empty,
so is $\A$. Thus $x$ has a neighbour outside $C$.
In $\QQ$, add $C\setminus H$ to a part in $\B$ that $x$ touches.
Every neighbour of $x$ in $H$ must avoid the new palette.

It remains to consider the case in which all three steps fail.
Then $\A$ consists of $h-3$ parts with one colour each in $M$
and one part with two colours in $I$. In particular, $|\A|=h-2$.

\smallskip\noindent
\emph{Connected sets that touch every part in $\B$.}
We claim that every connected set $U\subseteq C$ that touches
every part in $\B$ contains at least two vertices of $X$.

First, $U$ touches every part in $\A$. Otherwise choose $P\in\A$
that does not touch $U$ and a shortest path $L$ in $G[C]$ from
$U$ to a vertex $v$ that touches $P$. Only $v$ in $U\cup V(L)$ touches
$P$. Choose $Q\in\B$ that $v$ misses. A shortest path in
$G[U\cup V(L)]$ from $v$ to a vertex that touches $Q$ would allow the
path step, a contradiction.

Choose an inclusion-minimal connected subset $\mathdefn{U'}\subseteq U$ that
touches every part in $\B$. By the preceding paragraph, $U'$ also
touches every part in $\A$. Since no vertex of $C$ touches every part
in $\B$, a spanning tree of $G[U']$ has at least two leaves.
For each leaf $x$, the set $U'\setminus\{x\}$ is connected.
By minimality, some $Q\in\B$ touches $U'$ but does not touch
$U'\setminus\{x\}$. If $x$ misses some $P\in\A$,
take a shortest path in $G[U']$ from $x$ to a vertex that touches $P$.
Read in reverse, this path would allow the path step.
Thus every leaf belongs to $X$, proving the claim.

\smallskip\noindent
\emph{An independent separator in $X$.}
No $K_3$ model in $G[C]$ has all three branch sets meeting $X$.
Otherwise each branch set would touch every member of $\A$.
Together with the $h-2$ members of $\A$, these branch sets would
form a $K_{h+1}$ model in $G$.

Let $\mathdefn{T}$ be a breadth-first search tree of $G[C]$ rooted at a vertex
$\mathdefn{r}\in X$. Every edge of $G[X]$ belongs to $T$. Indeed, if an edge
$xy$ of $G[X]$ is not in $T$, neither end is an ancestor of the
other, since the depths of adjacent vertices differ by at most one.
The union of the $r$--$x$ and $r$--$y$ paths in $T$, with $x$ and
$y$ deleted, is connected, contains $r$ and touches both $\{x\}$
and $\{y\}$. These three sets give a forbidden $K_3$ model.

Start with $\mathdefn{W_0}=\{r\}$. Consider the other
vertices of $X$ in order of non-decreasing depth, adding each
vertex to $W_0$ if and only if its parent is not in $W_0$.
Since every edge of $G[X]$ belongs to $T$, the set $W_0$ is
independent. We show that each component of $G[C\setminus W_0]$
contains at most one vertex of $X$.

Let $x,y$ be distinct vertices of $X\setminus W_0$, with $x$ at
least as deep as $y$. The parent $w$ of $x$ belongs to $W_0$ and
lies on the $x$--$y$ path in $T$. Let $\mathdefn{D_x},\mathdefn{D_y}$ be the distinct
components of $T-w$ containing $x,y$, respectively. If a path in
$G[C\setminus\{w\}]$ joins $D_x$ and $D_y$, choose a shortest
such path. Add its internal vertices to $D_x$. The enlarged
$D_x$, the set $D_y$ and $\{w\}$ form a $K_3$ model with all
three branch sets meeting $X$, a contradiction.

\smallskip\noindent
\emph{Updating the partitions at the separator.}
By the claim, no component of $G[C\setminus W_0]$ touches every
member of $\B$. Choose an inclusion-minimal $\mathdefn{W}\subseteq W_0$
with this property. Since $C$ is connected and touches every
member of $\B$, the set $W$ is non-empty. Take $Z=W$ and give
every vertex of $W$ colour $\gamma$, which is possible since
$W$ is independent and $\gamma$ belongs to no palette.

Fix a component $H$ of $G[C\setminus W]$. Choose any $P\in\A$
and choose $Q\in\B$ that does not touch $H$. We show that every
component $D$ of $G[C\setminus H]$ touches both $P$ and $Q$.
Since $G[C]$ is connected, some vertex $w\in D$ touches $H$.
Necessarily $w\in W\subseteq X$, so $w$ touches $P$.

By minimality of $W$, some component of
$G[(C\setminus W)\cup\{w\}]$ touches every member of $\B$.
This component must contain $w$ since all other components were
already present in $G[C\setminus W]$. Thus the component consists
of $w$ and the components of
$G[C\setminus W]$ that $w$ touches. Since $H$ does not touch $Q$,
either $w$ touches $Q$ or one of these components other than $H$
touches $Q$. Every such component lies in $D$. Thus $D$ touches $Q$.

For the recursion on $H$, replace $C$ by $H$ in both partitions
and add $C\setminus H$ to $P$ in $\PP$ and to $Q$ in $\QQ$.
Both enlarged parts are connected by the preceding argument.
As before, no new adjacency arises between old parts, and the
neighbours of $H$ form a clique in each quotient.

Keep the palette of $P$ and replace the palette of $Q$ by
$\{\gamma\}$. The old palette of $Q$ imposed no restriction on
$H$, and every vertex of $H$ that touches $W$ now avoids $\gamma$.
The choice of $Q$ may depend on $H$, which is why we update the
partitions separately for each component.

In every step the colouring of $G[Z]$ respects the palette
restrictions at $C$. The restrictions passed to each $H$ preserve
all earlier restrictions on $H$ and prevent monochromatic edges
between $Z$ and $H$. Since each step colours at least one vertex
and distinct components of $G[C\setminus Z]$ have no edges between
them, the recursion gives the required colouring.
\end{proof}

\section{Fractional clustered colouring}\label{fractional}

We now prove the following  fractional clustered colouring theorem from the introduction. The proof uses three connected chordal partitions instead of two.

\begin{twofoldrestatement}
\twofoldstatement
\end{twofoldrestatement}
\begin{proof}
Let $\mathdefn{S}\subseteq V(G)$ be the set of processed vertices,
initially empty. We maintain three partitions $\mathdefn{\PP_1}$,
$\mathdefn{\PP_2}$ and $\mathdefn{\PP_3}$ of $S$ into sets that are
connected in $G$. Here the subscript indexes the partition.
For each vertex $v$ that we process, we \defn{omit} one index in
$\{1,2,3\}$ and \defn{assign} $v$ to the other two partitions.
For $i\in\{1,2,3\}$, let $\mathdefn{R_i}$ be the set of vertices
assigned to $\PP_i$.
As in Section~\ref{construction}, for each component $C$ of $G-S$
the parts of $\PP_i$ active at $C$ must pairwise touch.
We maintain that each component of $G[P\cap R_i]$ has at most
$6$ vertices for each $i$ and each $P\in\PP_i$.

\smallskip\noindent
\emph{Choosing a block.}
While $S\ne V(G)$, choose a component $C$ of $G-S$.
To choose a block $\mathdefn{Z}\subseteq C$, we adapt the argument of
Norin~\cite[Claim~(7)]{N} used in Lemma~\ref{path}.
Start with $Z=C$ and no marked vertices.
We \defn{mark} vertices of $Z$ with distinct indices in $\{1,2,3\}$.
An index is \defn{unused} if no vertex of the current block has
been marked with that index.

Replace $Z$ by an inclusion-minimal non-empty connected subset of
$Z$ that contains all marked vertices and touches every active part
at $C$ in each partition whose index is unused.
Stop if $|Z|=1$ or every unmarked vertex of $Z$ is a cutvertex of $G[Z]$.
Otherwise choose an unmarked vertex $x\in Z$ such that $G[Z]-x$
is connected. By minimality, there is an unused index $i$ and a
part $\mathdefn{P_i}\in\PP_i$ active at $C$ such that $x$ is the only vertex
of $Z$ that touches $P_i$.
Mark $x$ with $i$, record $P_i$ and repeat the minimisation.
Since each subsequent set contains $x$ and is a subset of
$Z$, only $x$ touches $P_i$ in the final block.
The procedure stops after at most three marks.

For each used index $i$, enlarge $P_i$ by $Z$.
For each unused index $i$, create the new part $Z$ in $\PP_i$.
Add $Z$ to $S$. Each enlarged part remains connected, and each new
part touches every part of the same partition previously active at $C$.
As in Section~\ref{construction}, these steps preserve the invariant
and create no new adjacency between existing parts.
Thus in each final quotient the earlier neighbours of each part
in the order of creation form a clique.

\smallskip\noindent
\emph{The shape of the block.}
Suppose $|Z|\geq2$. By the stopping rule, every leaf of
every spanning tree of $G[Z]$ is marked. Thus $Z$ contains two or
three marked vertices. No proper connected subset $Y$ of $Z$
contains all marked vertices. Otherwise, extending a spanning tree
of $G[Y]$ to a spanning tree of $G[Z]$ would give an unmarked leaf
in $Z\setminus Y$.

Take a shortest path $\mathdefn{L}$ in $G[Z]$ between two marked vertices.
If $L$ contains all marked vertices, then $G[Z]=L$.
Otherwise let $\mathdefn{L'}$ be a shortest path in $G[Z]$ from the third
marked vertex to $V(L)$. Both paths are induced, and
$Z=V(L)\cup V(L')$. Among the vertices of $L'$ outside $V(L)$,
only the penultimate vertex $y$ of $L'$ touches $V(L)$.
If $y$ had two non-consecutive neighbours on $L$, deleting the
vertices strictly between them on $L$ would leave a connected set
containing all three marks. Thus $y$ has one neighbour on $L$ or
two consecutive neighbours on $L$. In the first case $G[Z]$ is a
path or a subdivision of a claw. In the second case $G[Z]$ consists
of a triangle with a path attached at each vertex. Each path ends
at a marked vertex and may have length zero.

\smallskip\noindent
\emph{Assigning the vertices.}
At each vertex marked with $i$, omit $i$. Thus whenever $Z$
enlarges $P_i$, the only vertex of $Z$ that touches the old part
omits $i$. Consequently each component of $G[P\cap R_i]$ for
$P\in\PP_i$ lies in one block.

If $Z$ consists of one unmarked vertex, omit any index there.
For $|Z|\geq2$, choose a set $\mathdefn{D}\subseteq Z$,
called the \defn{centre}, as follows.
If $G[Z]$ is a path, take $D=\{v\}$, where $v$ is the internal
marked vertex if one exists, and any vertex of $Z$ otherwise.
If $G[Z]$ is a subdivision of a claw, take $D=\{v\}$, where $v$
is the vertex of degree three. In the remaining case take $D$ to
be the vertex set of the triangle.

Call each component of $G[Z\setminus D]$ an \defn{arm}.
Each arm $J$ induces a path in $G$ with a single marked vertex,
at the end farthest from $D$. Starting at that end, omit indices
in cyclic order $1,2,3$ along the path, beginning with the mark.
For any choice of omissions on $D$ consistent with the marks and
each $i\in\{1,2,3\}$, put $\mathdefn{H_i}:=G[Z\cap R_i]$.
Each component of $H_i$ meets each arm in at most two vertices.
Indeed, one of every three
consecutive vertices of the arm omits $i$, and only the end nearest
$D$ has a neighbour outside the arm in $G[Z]$.

Thus we need only consider components that meet $D$.
If $G[D]$ is a triangle, omit distinct indices at the three vertices
of $D$, respecting all marks. For each $i$, the component of $H_i$
that meets $D$ contains two vertices of $D$ and meets at most two
arms. Hence this component has at most $2+2+2=6$ vertices.

Now suppose that $D=\{v\}$. If there are at most two arms, any
omission at $v$ consistent with the marks gives a bound of
$1+2+2=5$ vertices per component. If there are three arms, $v$
is unmarked since all three leaves are marked. If each arm has
one vertex, the whole block has only four vertices and we may
omit any index at $v$. Otherwise choose an arm
$J$ with at least two vertices. Let $i$ and $j$ be the distinct
indices omitted at the two vertices of $J$ nearest to $v$.
Assign $v$ to $\PP_i$ and $\PP_j$. In each of $H_i$ and $H_j$,
the component containing $v$ meets $J$ in at most one vertex.
Thus each such component has at most $1+1+2+2=6$ vertices.
Figure~\ref{fig:blocks} illustrates the omissions for each shape of block.

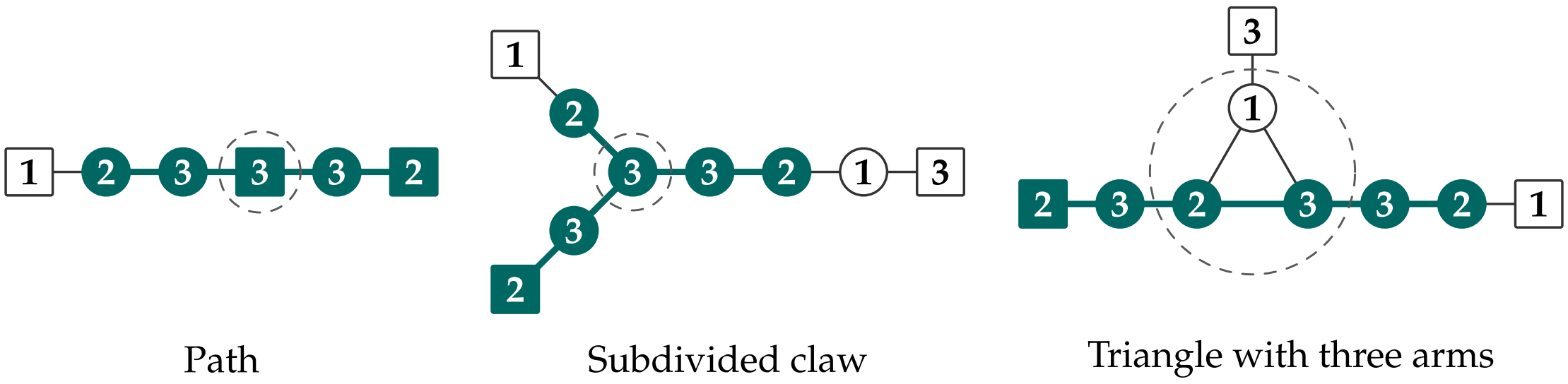
\begin{figure}[!htbp]
\centering\small
\begin{tikzpicture}[paper graph,
  index/.style={circle,draw,fill=white,minimum size=4.4mm,inner sep=0pt,
    font=\small\bfseries},
  marked/.style={rectangle,rounded corners=.5pt},
  central/.style={draw=figteal,fill=figteal,text=white},
  centre/.style={dashed,draw=black!65,line width=.55pt}]
  \draw (0,0) -- (3.6,0);
  \draw[model edge] (.72,0) -- (3.6,0);
  \draw[centre] (2.16,0) circle[radius=3.8mm];
  \node[index,marked] at (0,0) {1};
  \node[index,central] at (.72,0) {2};
  \node[index,central] at (1.44,0) {3};
  \node[index,central,marked] at (2.16,0) {3};
  \node[index,central] at (2.88,0) {3};
  \node[index,central,marked] at (3.6,0) {2};
  \node at (1.8,-1.75) {Path};
  \begin{scope}[xshift=5.65cm]
    \draw (-1.1,1.1) -- (0,0) -- (2.88,0);
    \draw[model edge] (-.55,.55) -- (0,0) -- (-1.1,-1.1)
      (0,0) -- (1.44,0);
    \draw[centre] (0,0) circle[radius=3.6mm];
    \node[index,central] at (0,0) {3};
    \node[index,central] at (-.55,.55) {2};
    \node[index,marked] at (-1.1,1.1) {1};
    \node[index,central] at (-.55,-.55) {3};
    \node[index,central,marked] at (-1.1,-1.1) {2};
    \node[index,central] at (.72,0) {3};
    \node[index,central] at (1.44,0) {2};
    \node[index] at (2.16,0) {1};
    \node[index,marked] at (2.88,0) {3};
    \node at (.89,-1.75) {Subdivided claw};
  \end{scope}
  \begin{scope}[xshift=11.45cm]
    \draw (-.52,-.3) -- (0,.6) -- (.52,-.3)
      (0,.6) -- (0,1.32) (1.96,-.3) -- (2.68,-.3);
    \draw[model edge] (-1.96,-.3) -- (1.96,-.3);
    \draw[centre] (0,0) circle[radius=9.6mm];
    \node[index] at (0,.6) {1};
    \node[index,marked] at (0,1.32) {3};
    \node[index,central] at (-.52,-.3) {2};
    \node[index,central] at (-1.24,-.3) {3};
    \node[index,central,marked] at (-1.96,-.3) {2};
    \node[index,central] at (.52,-.3) {3};
    \node[index,central] at (1.24,-.3) {3};
    \node[index,central] at (1.96,-.3) {2};
    \node[index,marked] at (2.68,-.3) {1};
    \node at (.36,-1.75) {Triangle with three arms};
  \end{scope}
\end{tikzpicture}
\caption{The three shapes of a non-singleton block.
Squares denote marked vertices and dashed circles enclose the centre $D$.
Each number is the omitted index. The shaded vertices form the component
of $H_1$ that meets $D$.}
\label{fig:blocks}
\end{figure}

\Needspace{4\baselineskip}
\smallskip\noindent
\emph{Colouring the quotients.}
Once $S=V(G)$, each quotient $G/\PP_i$ is a chordal minor of $G$.
Properly colour the three quotients with disjoint palettes of $h(G)$
colours each. For each $v\in R_i$, give $v$ the colour of the part
of $\PP_i$ containing $v$. Each vertex receives two distinct colours.
For any colour $a$ used on $G/\PP_i$, no edge of $G$ joins distinct
parts of $\PP_i$ of colour $a$. Thus every component induced by
the vertices receiving $a$ lies in $P\cap R_i$ for some part $P$
of colour $a$ and has at most $6$ vertices. The fractional bound follows from the weighting described after
Theorem~\ref{twofold}.
\end{proof}

\section{Excluding an odd complete minor}\label{odd}

This section proves our results for an excluded odd minor. 
We first give the construction of two chordal partitions (Theorem~\ref{odd-structure}), which is then modified to prove our proper colouring result (Theorem~\ref{odd-proper}). Finally, we prove Conjecture~\ref{conj-odd-cluster} for graphs of $\alpha\leq 2$.

\subsection{Chordal partitions and odd minors}

In the path step of Section~\ref{construction}, we would like to
alternate between the two partitions and assign each end of the
path to the part that the end misses. For this purpose we need a
path of odd length. The following variant of Norin's path lemma~\cite[Claim~(7)]{N}
allows one extra edge on the vertices of the path. The alternative
is a bipartite block that replaces the singleton step.

\begin{figure}[!htbp]
\centering\small
\begin{tikzpicture}[paper graph]
  \coordinate (p) at (0,0);
  \coordinate (w) at (2,0);
  \coordinate (u) at (3,1.35);
  \coordinate (v) at (4,0);
  \coordinate (z) at (6,0);
  \coordinate (x) at (8,0);
  \filldraw[fill=figblue!6,draw=figblue!55,rounded corners=9pt]
    (-.62,-.76) -- (2.05,-.76) -- (3.83,2.02) --
    (-.62,2.02) -- cycle;
  \node at (.1,1.28) {$K$};
  \draw (-1.65,0) -- (p) (x) -- (9.65,0) (u) -- (4.9,1.35);
  \node[old part] at (-1.65,0) {$P$};
  \node[old part] at (9.65,0) {$Q$};
  \node[old part] at (4.9,1.35) {$Q'$};
  \draw[model edge] (p) -- (w) -- (u) -- (v) -- (z) -- (x);
  \draw[draw=figred,line width=1pt] (w) -- (v);
  \foreach \a in {p,w,v,z,x}{
    \fill (\a) circle[radius=2.4pt];
    \node[below=5pt] at (\a) {$\a$};
  }
  \fill (u) circle[radius=2.4pt];
  \node[above=5pt] at (u) {$u$};
\end{tikzpicture}
\caption{An example for Lemma~\ref{odd-path} with $\A=\{P\}$,
$\B=\{Q,Q'\}$, $d=2$ and $L=vzx$.
The thick path $pwuvzx$ has odd length. The red edge $wv$ puts $v$
at distance $d$ from $p$, and it is the only extra edge on the thick path.}
\label{fig:odd-path}
\end{figure}
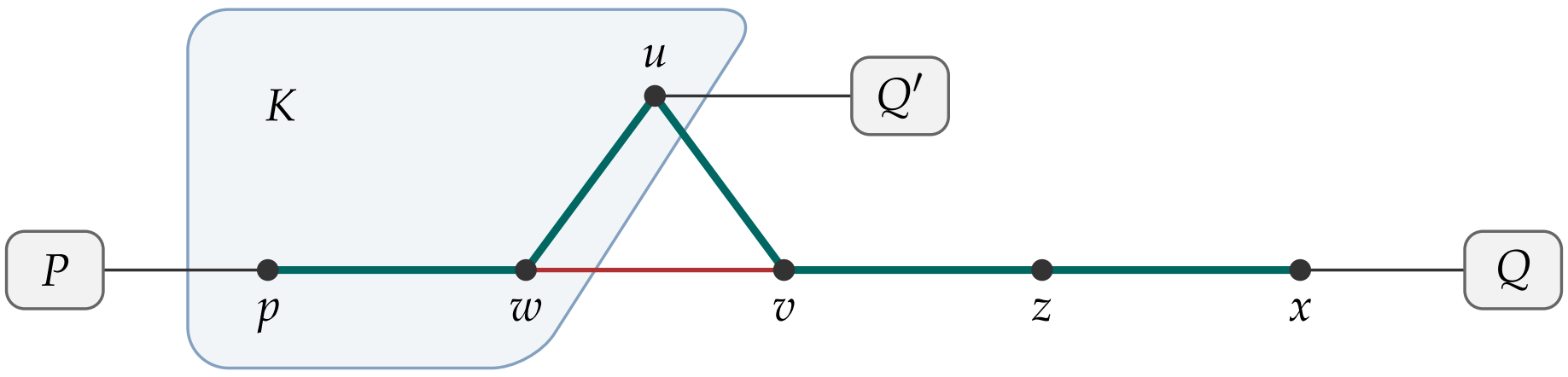

\begin{lemma}\label{odd-path}
Let $G$ be a graph and let $C$ be a non-empty connected subset of
$V(G)$. Let $\A$ and $\B$ be non-empty families of subsets of
$V(G)\setminus C$ such that every member of either family touches
$C$. Then at least one of the following holds.
\begin{enumerate}[label=(\roman*)]
\item For some $P\in\A$ and $Q\in\B$, there is a path
$x_0\ldots x_\ell$ of odd length in $G[C]$ such that $x_0$
is the unique vertex of the path that touches $P$ and $x_\ell$ is the
unique vertex of the path that touches $Q$. The subgraph induced by the
path vertices has at most one edge in addition to the path edges.
Any such edge is of the form $x_jx_{j+2}$.
\item Possibly after interchanging $\A$ and $\B$, there exist
$P\in\A$, a connected set $U\subseteq C$ and a vertex $p\in U$
such that $p$ is the unique vertex of $U$ that touches $P$.
Moreover, $G[U]$ is bipartite and the bipartition class containing
$p$ touches every member of $\B$.
\end{enumerate}
\end{lemma}
\begin{proof}
Choose an inclusion-minimal connected set $\mathdefn{U}\subseteq C$ that
touches every member of $\A\cup\B$. Let $p$ be a leaf of a
spanning tree of $G[U]$, or the only vertex if $|U|=1$.
By minimality, there is some $P\in\A\cup\B$ such that $p$ is the
only vertex of $U$ that touches $P$. By symmetry, assume that $P\in\A$.
Shrink $U$ to an inclusion-minimal connected subset that contains
$p$ and touches every member of $\B$.

Measure distances from $p$ in $G[U]$. If for some $Q\in\B$ the
minimum distance to a vertex that touches $Q$ is odd, a shortest path
to such a vertex gives (i). Thus we may assume that all these
minimum distances are even. The distances of adjacent vertices
differ by at most one. If every edge of $G[U]$ joins vertices
at different distances from $p$, the vertices at even distance
and those at odd distance give the bipartition in (ii).

Otherwise choose adjacent vertices $u,v$ at the same distance
$\mathdefn{d}$ from $p$. Let $\mathdefn{K}$ be the component of $G[U\setminus\{v\}]$
containing $p$. By the second minimality condition, some $Q\in\B$
does not touch $K$. In $G[U\setminus K]$ choose a shortest path
$\mathdefn{L}$ from $v$ to a vertex that touches $Q$. Such a path exists since every
component of $G[U\setminus\{v\}]$ other than $K$ touches $\{v\}$.

Take a shortest path from $p$ to $v$, or take a shortest path
from $p$ to $u$ followed by the edge $uv$. Both paths have all
their vertices except $v$ in $K$. Their lengths are $d$ and $d+1$,
so exactly one gives an odd-length path when followed by $L$
(see Figure~\ref{fig:odd-path}).
Only the first vertex of the resulting path touches $P$ and only the
last touches $Q$. No edge joins $K$ to $V(L)\setminus\{v\}$.
Since $v$ is at distance $d$ from $p$, the only possible extra edge
joins $v$ to the predecessor of $u$ on the shortest path to $u$.
This proves (i), reversing the path if the families were interchanged.
\end{proof}

We now use Lemma~\ref{odd-path} to prove the following analogue of
Theorem~\ref{structure} for odd minors. We construct the two partitions
so that each defines an odd model of its quotient.

\begin{oddstructurerestatement}
\oddstructurestatement
\end{oddstructurerestatement}
\begin{proof}
As in Section~\ref{construction}, maintain two partitions $\mathdefn{\PP},\mathdefn{\QQ}$
of the set $\mathdefn{S}$ of processed vertices, starting with $S=\varnothing$.
If the same vertex set is a part of both partitions, we treat the
two occurrences as separate parts, each with its own spanning tree,
labelling and vertex assignments.
Assign each vertex of $S$ to exactly one of the two parts containing
the vertex. Let $\mathdefn{R}$ and $\mathdefn{B}$ consist of the vertices assigned to
parts of $\PP$ and $\QQ$, respectively.

In each part maintain a spanning tree properly coloured with colours
$0$ and $1$, which we call \defn{labels}. The two labels of a vertex,
one in each partition, may differ. We require that each vertex has label $0$ in the part
to which the vertex is assigned. In each partition we also require
that any two parts that touch are joined by an edge whose ends
have the same label.

At each step choose a component $C$ of $G-S$. Write $\mathdefn{\A}$ and $\mathdefn{\B}$ for the
families of parts of $\PP$ and $\QQ$, respectively, that touch $C$.
As before, we maintain the invariant that the members of $\A$
pairwise touch and the members of $\B$ pairwise touch.
If no edge joins $C$ to $S$, choose any $x\in C$ and create the
part $\{x\}$ in both partitions. Give $x$ label $0$ in both parts
and assign $x$ to the part in $\QQ$.
Otherwise both $\A$ and $\B$ are non-empty.

\smallskip\noindent
\emph{Adding one vertex to existing parts.}
Suppose that some $x\in C$ touches a part $A$ of either partition
and every neighbour of $x$ in $A$ has label $1$.
Add $x$ to $A$ as a leaf of the spanning tree, give $x$ label $0$
and assign $x$ to $A$.
Choose any neighbour $y$ of $x$ in $S$ and let $A'$ be the part
containing $y$ in the other partition. Add $x$ to $A'$ by adding
$xy$ to the spanning tree of $A'$. Give $x$ the label opposite to
the label of $y$ in $A'$.

If no such step is possible, then every vertex of $C$ that touches
a part has a neighbour labelled $0$ in that part. Apply
Lemma~\ref{odd-path}.

\smallskip\noindent
\emph{Path step.}
In case (i), add the path to both $P$ and $Q$. Attach $x_0$ to
a neighbour labelled $0$ in $P$ and $x_\ell$ to a neighbour
labelled $0$ in $Q$. Extend both tree labellings along the path.
Since $\ell$ is odd, $x_i$ has label $0$ in $P$ for odd $i$
and in $Q$ for even $i$. Assign $x_i$ to that part.
Each vertex misses the old part to which the vertex is assigned.
Among the vertices of the path, only the possible extra edge
$x_jx_{j+2}$ has both ends assigned to the same part.

\smallskip\noindent
\emph{Bipartite step.}
In case (ii), assume by symmetry that $P\in\A$. Add $U$ to $P$
by attaching a spanning tree of $G[U]$ at $p$ to a neighbour
labelled $0$ in $P$. Make $U$ a new part of $\QQ$ with the same
spanning tree. Give $p$ label $1$ in $P$ and label $0$ in the
new part. Extend both labellings properly over $G[U]$.
Assign each vertex of $U$ to the part in which the vertex has
label $0$. Only $p$ touches the old part $P$, and $p$ is assigned
to the new part. For each $Q\in\B$, some vertex of $U$ labelled
$0$ in the new part touches $Q$ and thus has a neighbour labelled
$0$ in $Q$.

\smallskip\noindent
\emph{Verification.}
Each step adds a non-empty block in $C$ to $S$, so eventually
$S=V(G)$. In each partition the block forms a new part or enlarges
one active part. A new part touches every previously active part
of the same partition at $C$. Every part
active at a component remaining in $C$ is new or was active at $C$.
Thus the active parts in each partition still pairwise touch.
The active parts at other components are unchanged.

No step creates an adjacency between two old parts of the same
partition, since both parts would already have been active at $C$.
Consequently the earlier neighbours of each part in the order of
creation form a clique, so both quotients are chordal. Each edge
between parts with equally labelled ends persists as the parts grow.
A part created when no edge joins $C$ to $S$ touches no other part,
and the bipartite step joins its new part to each part that it
touches by such an edge. Hence any two touching parts of the same
partition are joined by an edge with equally labelled ends, so in
each partition the labelled spanning trees of the parts form an odd
model of the quotient. This proves (i).

Finally, no edge between blocks has both ends assigned to the same
part. Indeed, in the step that adds one vertex to existing parts,
all earlier neighbours in the chosen part have label $1$ and so
were assigned to the other partition. In the other steps each
vertex assigned to an old part misses that part before the step.
Within each block at most one edge has both ends assigned to the
same part. This proves (ii) and (iii).
\end{proof}

\subsection{Proper colouring}

Each colour class in Corollary~\ref{odd-cluster} induces a graph of
maximum degree at most $1$. Splitting each class into two independent
sets gives a proper $4h_o(G)$-colouring of every graph $G$.
We obtain the following stronger bound by modifying the construction
in the proof of Theorem~\ref{odd-structure}.

\begin{oddproperrestatement}
\oddproperstatement
\end{oddproperrestatement}
\begin{proof}
Put $\mathdefn{q}=h_o(G)$. If $q=1$, then $G$ is edgeless, so assume that
$q\geq 2$. Repeat the construction in the proof of
Theorem~\ref{odd-structure} with the following changes.
We allow vertices assigned to parts of $\PP$ to
have either label in those parts. We still require that each vertex
assigned to a part of $\QQ$ has label $0$ in that part.
We modify the steps so that, in each part, adjacent vertices
assigned to that part have distinct labels. In particular, the
vertices assigned to any one part of $\QQ$ are independent.

\smallskip\noindent
\emph{Adding one vertex to existing parts.}
Suppose that some $x\in C$ touches a part $P\in\A$ and all
neighbours of $x$ in $P$ have the same label.
Add $x$ to $P$ as a leaf of the spanning tree, give $x$ the opposite
label and assign $x$ to $P$. Choose any neighbour $y$ of $x$ in $S$
and let $Q'$ be the part of $\QQ$ containing $y$. Add $x$ to $Q'$ by
adding $xy$ to the spanning tree of $Q'$. Give $x$ the label opposite
to the label of $y$ in $Q'$.
Retain the original rule for $Q\in\B$ when $x\in C$ touches $Q$
and every neighbour of $x$ in $Q$ has label $1$.
Thus before applying Lemma~\ref{odd-path}, for each $P\in\A$,
every vertex of $C$ that touches $P$ has a neighbour of each
label in $P$. For each $Q\in\B$, every vertex of $C$ that
touches $Q$ has a neighbour labelled $0$ in $Q$.

\smallskip\noindent
\emph{Path step.}
Keep the tree and labelling in $Q$ as before, so $x_i$ has label
$0$ in $Q$ precisely when $i$ is even. Assign $x_0$ to $Q$.
If there is no extra edge, assign all other path vertices to $P$.

If the extra edge is $x_jx_{j+2}$, replace $x_jx_{j+1}$ by
$x_jx_{j+2}$ in the tree extending $P$. Label this tree properly,
keeping the old labels in $P$. Assign the even-indexed end of
$x_jx_{j+1}$ to $Q$ as well, and assign all remaining vertices
of the path to $P$. If $j=0$, the even-indexed end is $x_0$.
Otherwise this end is not adjacent to $x_0$. Thus the path vertices
assigned to $Q$ are independent. Since $\ell$ is odd, all these
vertices miss the old part $Q$. The path vertices assigned to $P$
miss the old part $P$, and every edge between them belongs to the
new tree in $P$.

The bipartite step needs no change, whichever partition receives
the new part. In particular, when a new part of $\PP$ is created,
only vertices labelled $0$ are assigned to the new part.
The proof of chordality and the bound on clique size are unchanged.
Hence a proper $q$-colouring of $G/\QQ$ gives a proper colouring
of $G[B]$.

\smallskip\noindent
\emph{Colouring the vertices assigned to parts of $\PP$.}
As the construction proceeds, we colour the vertices of $R$ using
$2q-1$ colours disjoint from those used on $B$. For each component
$C$ of $G-S$, give each $P\in\A$ an ordered pair of
distinct colours, one for each label. All these colours at $C$
must be distinct. Each vertex of $P\cap R$ with a neighbour in $C$
must have the colour corresponding to its label in the pair for $P$
at $C$.

When assigning a vertex to an existing part of $\PP$, use the
colour for the label of the vertex in that part. Adjacent vertices
assigned to the same part have distinct labels, and distinct active
parts have disjoint pairs of colours. Thus the colouring remains
proper. At each remaining component retain the pairs of
the old parts that still touch the component.

Suppose that the next block $U$ forms a new part of $\PP$.
For each $P\in\A$, every vertex of $C$ that touches $P$
has a neighbour of each label in $P$.
This holds vacuously for the initial singleton step.
Thus the trees of $\A$ together with any properly $2$-labelled
spanning tree of $G[C]$ form an odd $K_{|\A|+1}$ model.
Hence $|\A|\leq q-1$. Choose a colour $\mathdefn{\gamma}$ outside all
pairs at $C$ and give $\gamma$ to every vertex assigned to $U$.
These vertices form an independent set and all have label $0$ in $U$.

Let $D$ be a component of $G[C\setminus U]$ that touches $U$.
We claim that at most $q-2$ old parts of $\A$ touch $D$.
Otherwise $|\A|=q-1$ and every member of $\A$ touches both $U$
and $D$. Properly label a spanning tree of $G[D]$ so that some
edge from $D$ to $U$ has equally labelled ends. Thus the trees of
$\A$ together with the trees on $U$ and $D$ form an odd $K_{q+1}$
model, a contradiction.

Consequently at most $2q-4$ colours occur in the retained pairs
at $D$. Give $U$ the pair consisting of $\gamma$ for label $0$
and any other colour outside the retained pairs for label $1$.
The second colour may be chosen separately at each such $D$,
since no edge joins distinct components. This maintains the
required pairs and completes the proper colouring with
$q+(2q-1)=3q-1$ colours.
\end{proof}

\subsection{Graphs of independence number at most $2$}\label{alpha-two}

We now prove Conjecture~\ref{conj-odd-cluster} for graphs with $\alpha\leq2$. Plummer, Stiebitz and Toft~\cite[Theorem~3.3(a)]{PST} used induced paths on three vertices as branch sets of complete models. Kawarabayashi and Song~\cite[Section~4, Claim~2]{KS} and
Kawarabayashi, Wood and Yip~\cite[Lemma~16]{KWY} used such paths
in odd complete models. We choose two such paths so that their six
vertices can also be coloured with two colours and clustering at most $2$.

\begin{theorem}\label{thm-alpha}
Every graph $G$ with $\alpha(G)\leq 2$ has an $h_o(G)$-colouring
with clustering at most $2$.
\end{theorem}
\begin{proof}
We proceed by induction on $\mathdefn{n}:=|V(G)|$. Let $\mathdefn{F}$ be the complement of $G$.
Since $\alpha(G)\leq 2$, the graph $F$ is triangle-free.
If $F$ is bipartite, then one side of a bipartition of $F$ is a
clique in $G$ of size at least $\lceil n/2\rceil$.
Thus $h_o(G)\geq\lceil n/2\rceil$.
Partition $V(G)$ into pairs and at most one singleton, and give
each part a distinct colour.

Now suppose that $F$ is not bipartite. We find a non-empty set
$\mathdefn{S}\subseteq V(G)$ such that $G[S]$ has a $2$-colouring with
clustering at most $2$ and $h_o(G-S)+2\leq h_o(G)$.
The result then follows by applying induction to $G-S$ and using
two new colours on $S$.

To prove the inequality, we extend an odd $K_{h_o(G-S)}$ model in
$G-S$ by two trees. As observed by K\"uhn, Sauermann, Steiner and
Wigderson~\cite[Appendix~A]{KSSW}, we may assume that every tree
of the model contains a vertex labelled $0$. Indeed, every tree
with at least two vertices contains both labels. All singleton
trees have the same label, since each pair must be joined by an
edge with equally labelled ends. Thus we can exchange the two
labels throughout the model if necessary.

Let $\mathdefn{C}$ be a shortest odd cycle in $F$. Since $F$ is triangle-free,
$C$ has length at least five. A chord would give a shorter odd
cycle, so $C$ is induced. Suppose first that $C$ has length five
and is a component of $F$. Take $S=V(C)$. Give three consecutive
vertices of $C$ one colour and the other two vertices a second
colour. The first class induces just one edge in $G$ and the second
is independent. Every vertex of $S$ is adjacent in $G$ to every
vertex outside $S$. Thus two vertices of $S$ that are adjacent in
$G$ extend the model as singleton trees labelled $0$.

In all other cases, $F$ contains a path $v_1\ldots v_6$ such that
the only possible edges of $F$ between non-consecutive vertices
of the path are $v_1v_4$ and $v_2v_6$.
If $C$ has length at least seven, take six consecutive vertices of $C$.
Otherwise, write $C=v_2v_3v_4v_5v_6v_2$, where $v_2$ has a neighbour
$v_1$ outside $V(C)$ in $F$. Since $F$ is triangle-free, $v_1$
is adjacent in $F$ to neither $v_3$ nor $v_6$ and to at most one of
$v_4$ and $v_5$. Reversing the order around $C$ if necessary,
we may assume that $v_1$ is not adjacent to $v_5$ in $F$.

Take $S=\{v_1,\ldots,v_6\}$. Give $\{v_1,v_2,v_3\}$ one colour and
$\{v_4,v_5,v_6\}$ a second colour. The only monochromatic edges
of $G[S]$ are $v_1v_3$ and $v_4v_6$ (see Figure~\ref{fig:six-vertices}).

\begin{figure}[!htbp]
\centering\small
\begin{tikzpicture}[paper graph]
  \foreach \panel in {0,1}{
    \begin{scope}[xshift=\panel*7.8cm]
      \coordinate (v1) at (0,0);
      \coordinate (v2) at (3,2.5);
      \coordinate (v3) at (1.7,.8);
      \coordinate (v4) at (6,0);
      \coordinate (v5) at (3,3.6);
      \coordinate (v6) at (4.3,.8);
      \draw[optional edge] (v1) -- (v4) (v2) -- (v6);
      \ifnum\panel=0\relax
        \draw (v1) -- (v2) -- (v3) -- (v4) -- (v5) -- (v6);
        \node at (3,-.65) {$F[S]$};
      \else
        \draw (v1) -- (v3) -- (v5) (v1) -- (v6) (v2) -- (v4);
        \draw[model edge] (v1) -- (v5) -- (v2) (v3) -- (v6) -- (v4);
        \node at (3,-.65) {$G[S]$};
      \fi
      \foreach \i/\vstyle/\lab in {1/red vertex/0,2/red vertex/0,3/red vertex/0,
                                   4/blue vertex/0,5/blue vertex/1,6/blue vertex/1}{
        \node[\vstyle,minimum size=5.8mm,inner sep=0pt] at (v\i)
          {\ifnum\panel=0\relax $v_{\i}$\else $\lab$\fi};
      }
    \end{scope}
  }
\end{tikzpicture}
\caption{Each dashed edge belongs to exactly one of $F[S]$ and $G[S]$.
The thick edges form the two new labelled trees.}
\label{fig:six-vertices}
\end{figure}
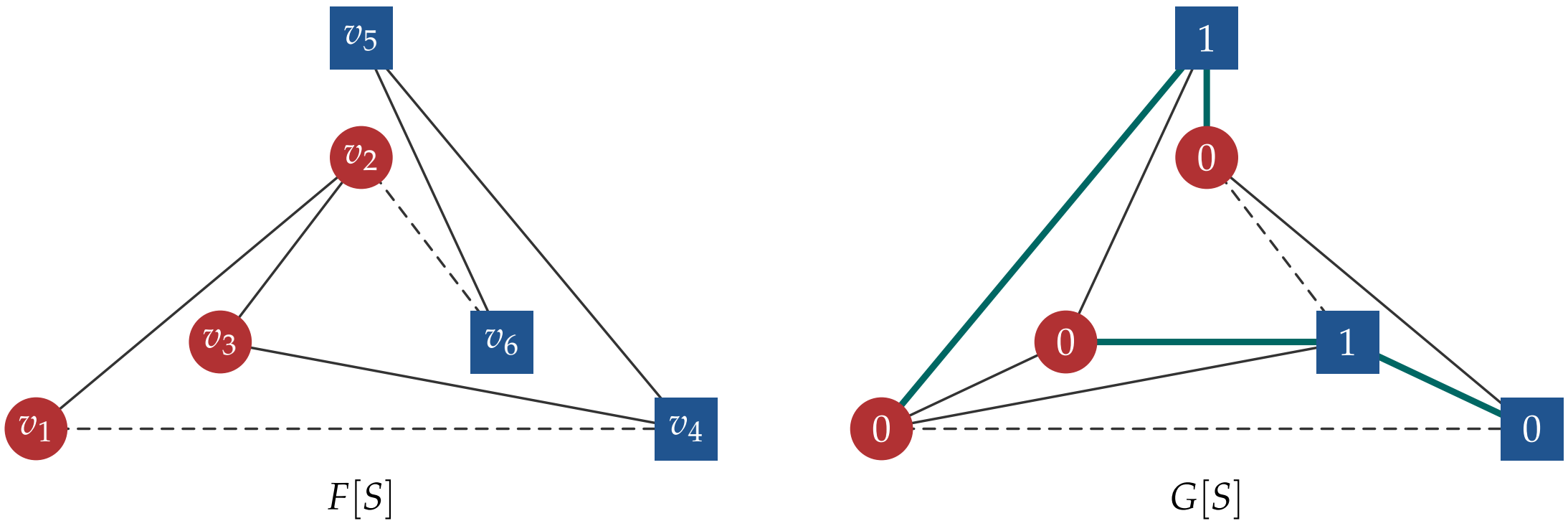

For the two new trees, use the induced paths $v_1v_5v_2$ and
$v_3v_6v_4$ in $G$. Label the ends of each path $0$ and the
middle vertex $1$. Since the ends of each path are non-adjacent
in $G$ and $\alpha(G)\leq 2$, every vertex outside the path
has a neighbour among its ends. Thus each new tree is joined to
every old tree by an edge with both ends labelled $0$.
The same argument gives such an edge between the two new trees.
This proves $h_o(G-S)+2\leq h_o(G)$.
\end{proof}

\subsection*{Acknowledgement}

Thanks to Pat Morin for sharing his insightful conjecture. Thanks to Sergey Norin for sharing a preliminary version of~\cite{N} prior to public release. Thanks to Robert Hickingbotham for helpful conversations about chordal partitions. 

\subsection*{AI Statement}

This paper was inspired by the proof of Sergey Norin~\cite{N}  discovered by GPT Astra 6.3. The results of this paper were discovered in conversation with GPT Astra 6.3. A first draft of the proofs was produced by GPT Astra 6.3. The author thoroughly revised the paper. 

\subsection*{Postscript} After finishing the paper, I learned that  Wouter Cames van Batenburg \cite{Wouter} independently proved that every graph $G$ is $3\,h(G)$-colourable, and that every triangle-free graph $G$ is $2\,h(G)$-colourable. The proof also uses chordal partitions, and was found using Astra 6.3. In particular, he shows that every graph $G$ has three connected chordal partitions $\PP_1,\PP_2,\PP_3$ and pairwise disjoint sets $V_1, V_2, V_3$, whose union is $V(G)$, such that $X \cap V_i$ is independent for every $X \in \PP_i$ for each $i\in\{1,2,3\}$. Colouring $V_i$ using an $h(G)$-colouring of $G/\PP_i$ shows that $\chi(G)\leq3\,h(G)$.

\end{document}